\documentclass{l4dc2027}

\title[Globally Convergent Federated LQR for Heterogeneous Dynamical Systems]{Globally Convergent Federated LQR for Heterogeneous Dynamics \vspace{0.3in}}
\usepackage{times}
\usepackage{float}
\RestyleAlgo{ruled}

\usepackage{amssymb}
\usepackage{subcaption}

\newcommand{\cC}{\mathcal{C}}
\newcommand{\cD}{\mathcal{D}}

\newcommand{\cS}{\mathcal{S}}

\newcommand{\cN}{\mathcal{N}}

\newcommand{\cV}{\mathcal{V}}

\DeclareMathOperator{\argmin}{argmin}
\newtheorem{assumption}{Assumption}
\newtheorem{fact}{Fact}
\RestyleAlgo{ruled}
\SetAlgoCaptionSeparator{:}

\author{\Name{Jongmin Lee} \Email{jongmlee@engineering.upenn.edu} \\
\Name{Nikolai Matni} \Email{nmatni@engineering.upenn.edu}  \\
\addr All authors are with the Department of Electrical and Systems Engineering, University of Pennsylvania}

\begin{document}

\maketitle

\begin{abstract}%
We study the client drift issue in the federated LQR problem with heterogeneous dynamical systems. In federated learning, agents perform multiple updates on their local servers and periodically communicate with the central server   for privacy and communication efficiency. However, these local updates induce \emph{client drift} under heterogeneous dynamics, causing local iterates to move toward locally optimal solutions and potentially leading to unstable convergence. In this work, we propose federated LQR methods that converge to a globally optimal controller under a sufficiently small heterogeneity bound. To our knowledge, these are the first global convergence results that address client drift in federated LQR. 
\end{abstract}


\section{Introduction}

Federated learning (FL) has emerged as an important paradigm in modern large-scale optimization and learning frameworks. In contrast to traditional centralized learning,
FL considers a setting in which the training data are distributed over multiple agents or local information sources. 
Specifically, each agent performs multiple computations on its local server and sends updates to the central server in each communication round. Then, the server aggregates them and broadcasts the aggregated updates to the agents. This FL framework is promising when privacy constraints restrict the sharing of local training data and communication constraints require limiting the number of communication rounds, making centralized learning undesirable.

Recently, the FL framework has been actively applied to various fields including networked systems,  multi-task learning, and reinforcement learning. In particular, growing interest in multi-task learning, together with advances in policy-based reinforcement learning, has motivated research on federated policy gradient methods. In this work, we focus on federated policy gradient methods for the linear quadratic regulator (LQR) problem, in which multiple agents collaboratively learn a shared controller for heterogeneous dynamical systems without sharing local dynamics. Several prior works have already proposed federated methods with theoretical convergence analyses, and related control-theoretic questions have also been actively studied. Those works consistently demonstrate the effectiveness of federated learning for solving control problems.

However, surprisingly, prior works on federated LQR do not sufficiently address the ``\emph{client drift issue}'', which has been identified as a fundamental issue in federated learning. To reduce the communication cost, a typical FL algorithm makes each agent perform multiple local updates before communicating with the central server. However, when clients have  non-identical dynamics, their local objectives may have different minimizers, causing local iterates
to drift toward locally optimal controllers. This client drift can impair global convergence of FL algorithms and lead to a persistent gap from the shared optimum. Although, in the federated optimization literature, several federated methods addressing client drift have been actively studied, this issue remains largely unexplored in the federated LQR setting.

\paragraph{Contribution} In this work, we address the client drift issue in federated LQR by proposing new federated policy gradient methods with the following global convergence guarantee:
\vspace{0.05in}

\noindent\textbf{Theorem (Main result, Informal)}
    \emph{Under suitable initialization, stepsizes, and sufficiently small system heterogeneity, our federated policy gradient methods for the LQR problem achieve linear convergence toward the globally optimal controller.}

\vspace{0.05in}

\noindent To the best of our knowledge, this is the first global linear convergence result addressing the client drift issue in the federated LQR problem. To achieve this result, we propose FedLinLQR and FedSplitLQR, motivated by prior work on federated optimization \citep{mitra2021linear,pathak2020fedsplit}. Intuitively, FedLinLQR addresses client drift by incorporating the global gradient into local updates, and FedSplitLQR uses an operator splitting framework that, notably, incurs no additional communication cost. We prove that both algorithms achieve linear convergence to the globally optimal controller (Theorem~\ref{thm_Fedlin} and \ref{thm_fedsplit}). To establish these guarantees, we first derive an explicit condition on system heterogeneity under which the shared objective satisfies a gradient domination property (Lemma~\ref{PL_lem}). Particularly, for the convergence of FedSplitLQR, we conducted a novel Lyapunov function analysis that ensures that all local and server policies remain jointly stabilizing and further leads to linear convergence toward a globally optimal controller.
 
\subsection{Prior works}
\paragraph{Federated learning.}
Federated learning, in which agents perform local updates without sharing their raw data \citep{konevcny2016federated,konevcny2016federatedd}, has been recently applied to reinforcement learning \citep{qi2021federated,wang2023federated} and multi-task learning \citep{smith2017federated,mills2021multi}. In the classical FL literature, \citet{mcmahan2017communication} proposed FedAvg, which combines multiple local gradient updates with periodic aggregation at the central server. However, under heterogeneous local objectives, local updates can introduce a ``client-drift'' effect that impairs global  convergence \citep{zhao2018federated, li2019convergence}. To address this issue, several methods including SCAFFOLD, FedSplit, and FedLin \citep{karimireddy2020scaffold,pathak2020fedsplit,mitra2021linear} have been proposed based on different optimization strategies.

More recently, federated learning has been applied to control problems \citep{weber2024combining}, including system identification \citep{wang2023fedsysid,kecceci2024novel} and controller learning \citep{wang2023model,rostami2026scalar}. In particular, for the LQR problem, \cite{ren2020qr} studies a federated policy gradient method  under identical dynamics while   \citet{wang2023model} proposed FedLQR for heterogeneous dynamics.  Additionally,  \cite{toso2026multitask} investigated measures of system heterogeneity and their implications for performance guarantees.

\paragraph{Policy gradient methods for the LQR problem.} Global convergence of policy gradient methods for the LQR problem was first established by \citet{fazel2018global}, with further analysis provided by \citet{bu2019lqr}.  \citet{zhang2021policy} extended the analysis of policy gradient methods to mixed $\mathcal H_2/\mathcal H_\infty$ control. In the federated LQR setting, \citet{ren2020qr, wang2023model} first developed policy gradient methods, and more recently, \citet{stamouli2025policy} analyzed policy gradient methods for multitask LQR. \citet{fujinami2025policy} studied their convergence under domain randomization.

\section{Federated Learning for the LQR problem}

\subsection{Problem setup}
Consider a system with $M$ agents, where each agent has its own linear time-invariant dynamical system
\[x^i_{t+1}=A_ix^i_t+B_iu^i_t+w_t\]
for all $i\in[M]$, where $w_t\sim\cN(0,\Sigma_0)$ are i.i.d. over time  with $\Sigma_0\succ0$. For each agent and its dynamics, we define the infinite-horizon linear quadratic regulation cost function with shared positive definite
matrices $Q\succ0$, $R\succ0$ as
\[J_i(K_i)=\liminf_{T\rightarrow \infty} \frac{1}{T} \mathbb{E}\left[\sum^{T-1}_{t=0}({x^i_t}^\top Q x^i_t +{u^i_t}^\top R u^i_t)\right],\]
where $u^i_t=-K_ix^i_t$.
Then, the objective of the federated LQR problem is
\[J(K)=\frac{1}{M}\sum^M_{i=1}J_i(K),\]
where $K$ is a shared controller. The goal of the federated LQR problem is to find an optimal controller $K^\star$ that minimizes $J(K)$.

Now, we assume that the agents have similar but non-identical dynamics. In particular, we consider a low-heterogeneity regime of dynamical systems satisfying the following assumption.
\begin{assumption}[Heterogeneity bound for systems]\label{assum_hete_dyn}
For some $\epsilon>0$, $\{A_i\}_{i=1}^M$ and $\{B_i\}_{i=1}^M$ satisfy
    \[\max_{i,j\in[M]}\left(\|A_i-A_j\|_2+\|B_i-B_j\|_2\right)\le\epsilon.\]
\end{assumption}
We note that prior work shows that a large heterogeneity bound for systems can make it impossible
to find a common stabilizing controller \cite[Propositions~1 and~2]{wang2023model}.
This motivates the previous assumption and finding a suitable heterogeneity bound in this federated LQR problem.

\subsection{FedLQR}

We briefly review the FedLQR framework, a federated policy gradient method for LQR problems proposed in \citep{wang2023model}. Algorithm~\ref{alg:fedlqr} is the exact-gradient version of FedLQR, and Fact~\ref{fact_lqr} states its theoretical convergence result (for the precise algorithm and statement, please refer to Algorithm~1 and Corollary~1 of  \cite{wang2023model}). As Algorithm~\ref{alg:fedlqr} shows, each of the $M$ agents interacts with its own dynamical system and updates its local controller through a policy gradient method \citep{fazel2018global}. At each communication round, the agents send their local updates to a central server, and the server aggregates these updates and broadcasts the resulting shared controller. Then, agents use this shared controller to initialize the next round of local updates.

\begin{algorithm}[h]
    \nointerlineskip\hrule height 0.4pt
    \SetAlgoNoLine
    \SetKwFor{ForEach}{for each}{do}{end for}
    \vspace{2pt}
    \caption{Federated policy gradient for the LQR}
    \vspace{2pt}
    \nointerlineskip\hrule height 0.4pt
    \label{alg:fedlqr}
\vspace{2pt}
    \textbf{Input:} $K^0\in\cS$, $\eta_t>0$,
 $\eta_g>0$,
    $T,E$\;

    \KwOut{Controller $K^T$}

    \For{$t=0,\dots,T-1$}{
        \For{$i\in[M]$}{
            $U_i^{t,0}=K^t$\;

            \For{$n=0,\dots,E-1$}{
                $U_i^{t,n+1}=U_i^{t,n}
                -\eta_t
                \nabla J_i(U_i^{t,n})$\;
            }
            Agent $i$ sends $U_i^{t,E}-K^t$ to the server\;
        }
        The server computes and broadcasts
        $K^{t+1}=K^t+\frac{\eta_g}{M}
        \sum_{i=1}^M(U_i^{t,E}-K^t)$\;
    }

        \nointerlineskip\hrule height 0.4pt
\end{algorithm}

\begin{fact}[Informal]\label{fact_lqr}
    Under suitable initialization, stepsizes, and sufficiently small heterogeneity, Algorithm~\ref{alg:fedlqr} exhibits
    \[J(K^t)-J(K^\star)
    \le q^t\max_{i\in[M]}\bigl(J_i(K_1)-J_i(K_i^\star)\bigr)
    +B(\epsilon),\]
    where $q\in(0,1)$, $B(\cdot)$ is a nonnegative deterministic function determined by the problem parameters, and $K_i^\star$ is a minimizer of $J_i$.
\end{fact}
Fact~\ref{fact_lqr} bounds the objective gap of FedLQR by a linearly decaying term and some constant related to the system heterogeneity bound. According to \cite{wang2023model}, this is the first result that quantifies the influence of system heterogeneity on convergence in the federated LQR problem.

\subsection{Client drift}
However, one issue with Fact~\ref{fact_lqr} is the presence of $B(\epsilon)$ in the bound. This implies that even as the number of iterations increases, this heterogeneity-dependent term remains, and, therefore, the bound does not guarantee convergence to a globally optimal controller. This phenomenon is closely related to the client drift issue, which has been identified as a fundamental issue in FL.

\begin{figure}[h]
    \centering\includegraphics[width=1\linewidth]{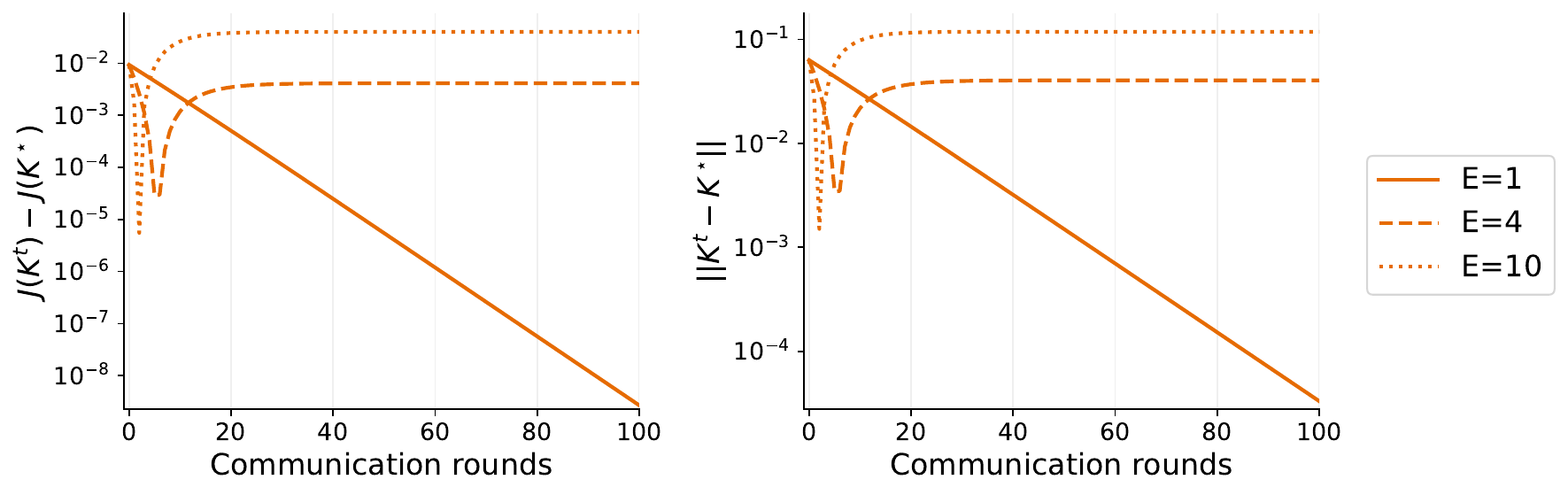}
    \vspace{-.15in}
    \caption{Effect of the number of local updates $E$ on the convergence of FedLQR in terms of the cost gap (left) and controller error (right). When $E=1$, FedLQR reduces to a centralized policy gradient method.}
    \label{fig:client_drif}
\end{figure}
Client drift can arise from multiple local updates under heterogeneous dynamics. To illustrate this, we run FedLQR with scalar dynamics and stepsizes $\eta_t=0.05,\eta_g=0.3$ (for the exact description of the dynamical systems, refer to Section~\ref{sec_numeric}). As Figure~\ref{fig:client_drif} shows, FedLQR converges to a suboptimal controller with multiple local updates, and the optimality gap increases with the number of local updates. Roughly speaking, client drift comes from the fact that the agents have local objectives with different minimizers, causing their local iterates to drift toward locally optimal controllers as they perform more local updates.

This client drift issue has been studied as a fundamental challenge in classical FL, and several methods have been proposed to address it \citep{karimireddy2020scaffold,pathak2020fedsplit,mitra2021linear}. Nevertheless, to our knowledge, no prior work in the federated LQR setup sufficiently addresses this client drift issue for global convergence.

In this work, we propose new federated LQR methods and prove that their objective converge to the shared global minimum under sufficiently small system heterogeneity. Although our methods are motivated by \cite{mitra2021linear,pathak2020fedsplit}, the convergence guarantees in those works do not directly extend to our setting. This is because our analysis must address the nonconvexity of the LQR objective while ensuring that all inner and server policies remain jointly stabilizing throughout the iterations.

\subsection{Notation}

For a square matrix $A$, $\rho(A)$ denotes its spectral radius. For a positive integer $M$, $[M]$ denotes $\{1,2,\dots,M\}$. $\|\cdot\|_2$ denotes the Euclidean norm for vectors and the spectral norm for matrices, and $\|\cdot\|_F$ denotes the Frobenius norm. 
For a point $x$ and a set $X$, define $\operatorname{dist}_F(x,X)=\inf_{x'\in X}\|x-x'\|_F$. For a symmetric matrix $A$, $\lambda_{\min}(A)$ denotes its smallest eigenvalue.

\section{Globally convergent federated LQR algorithms}

In this section, we present our novel algorithms with  linear convergence guarantees toward a globally optimal controller. For this purpose, we first construct a heterogeneity bound and prove a gradient domination lemma under this bound.

\subsection{Heterogeneity bound and gradient domination lemma}\label{subsec:3.1}

To construct our heterogeneity bound, we start from given nominal dynamics $(A_1,B_1)$ and a stabilizing initial controller $K_1$ satisfying $\rho(A_1-B_1K_1)<1$. We first define
\[\cC =\{K\in\cS_1:J_1(K)\le M(J_1(K_1)+1)\},\]
where $M$ is the number of agents and $J_1$ is the local cost for the nominal system. By analyzing this nominal dynamics, we can also define a positive finite constant $\bar{\delta}$, which depends on the nominal dynamics and $\cC$. We can further define positive finite constants $C_0,C_\Sigma,G,C_T$ that bound the relevant derivatives, whose boundedness is guaranteed by compactness of the corresponding domains (for details, please refer to Appendix~\ref{pf_3.1}).

Based on these constants, we now define the heterogeneity bound
\[\delta =\min\left\{\bar{\delta},\frac{1}{2C_0},\frac{a\sigma}{2(aC_\Sigma+GC_T)}\right\}>0,\]
where $a=\lambda_{\min}(R)$ and $\sigma=\lambda_{\min}(\Sigma_0)$. We use this heterogeneity coefficient to bound the deviations of $\{A_i\}_{i=2}^M$ and $\{B_i\}_{i=2}^M$ from $A_1,B_1$ through the following assumption.
\begin{assumption}[Heterogeneity bound for dynamics]\label{assump_Hete_bd}
The given dynamics $\{A_i, B_i\}_{i=1}^M$ satisfy
    \[\max_{i\in[M]}\left(\|A_1-A_i\|_2+\|B_1-B_i\|_2\right)\le\delta.\]
\end{assumption}
Under this assumption, define
\[\cS = \bigcap_{i=1}^M\cS_{(A_i,B_i)}, \qquad \text{where}\quad \cS_{(A_i,B_i)}=\{K:\rho(A_i-B_iK)<1\}.\]
Then, a globally optimal controller $K^\star$ for $J$ exists in $\cS$, as shown in Lemma 7 in Appendix~\ref{pf_3.1}.

Then, we are now ready to introduce the gradient domination lemma. For this purpose, define
\[w=a-\frac{\delta(aC_\Sigma+GC_T)}{\sigma}>0,\qquad \mu=\frac{2w\sigma^2}{q_\cC}>0,\]
where $q_\cC=\max_{K\in\cC}\|\Sigma_1(K)\|_2$ and $\Sigma_1(K)$ is the steady-state covariance of  $(A_1,B_1)$. 
\begin{lemma}[Gradient domination lemma]\label{PL_lem}
Assume Assumption~\ref{assump_Hete_bd}. Then, we have
\[\|\nabla J(K)\|_F^2\ge 2\mu(J(K)-J(K^\star))\qquad \forall K\in\cC.\]
\end{lemma}
As \cite{fazel2018global} showed in the analysis of policy gradient methods for the LQR problem, the gradient domination lemma plays a crucial role in convergence analysis with a nonconvex objective. Our gradient domination lemma plays a similar role in the analysis of the nonconvex federated LQR cost as shown in the proof of Theorem~\ref{thm_Fedlin} and ~\ref{thm_fedsplit}. We briefly note that \cite{fujinami2025policy} also introduces a gradient domination lemma to study the domain randomization setup, but uses a different heterogeneity bound and different proof techniques.

\subsection{FedLinLQR}\label{subsec_3.2}
 We are now ready to introduce FedLinLQR, motivated by \cite{mitra2021linear}.
\begin{algorithm}[H]
        \SetAlgoNoLine
    \nointerlineskip\hrule height 0.4pt
    \vspace{2pt}
    \caption{FedLin for the LQR problem}
    \label{algo_fedlin}
    \label{alg:fedlin-lqr}
    \vspace{2pt}
    \nointerlineskip\hrule height 0.4pt
    \vspace{2pt}

    \KwIn{$K^0 \in \cS$, $\eta>0$,
    $T, \{E_t\}^{T-1}_{t=0}$ }
    \KwOut{$K^T$}

    \For{$t=0,\dots,T-1$}{
        Each agent $i$ sends $\nabla J_i(K^t)$ to the server and
        the server computes and broadcasts
        $\nabla J(K^t)$\;

        \For{$i\in[M]$}{
            $U_i^{t,0}=K^t$\;
            \For{$n=0,\dots,E_t-1$}{
                $U_i^{t,n+1}=U_i^{t,n}
                -\frac{\eta}{E_t}\bigl(
                \nabla J_i(U_i^{t,n})-\nabla J_i(K^t)
                +\nabla J(K^t)\bigr)$\;
            }
            Agent $i$ sends $U_i^{t,E_t}$ to the server\;
        }
        The server computes and broadcasts
        $K^{t+1}=\frac1M\sum_{i=1}^M U_i^{t,E_t}$\;
    }

    \vspace{2pt}
    \nointerlineskip\hrule height 0.4pt
\end{algorithm}

As Algorithm~\ref{alg:fedlin-lqr} describes, before starting the local iterations, agents send their gradients to the central server, and the server computes the average gradient and sends it back. Each agent then uses it during the local iterations to handle client drift.
Specifically, if $K^t$ is a global minimizer $K^\star$ satisfying $\nabla J(K^\star)=0$,  the local update rule implies
$\nabla J_i(U_i^{t,n})-\nabla J_i(K^\star)+\nabla J(K^t)=0$
and $U_i^{t,n}=K^t=K^\star$ throughout the local iterations. FedLin uses the global gradient in local updates to counteract drift toward suboptimal controllers. 

Now, to introduce the linear convergence result of FedLinLQR, define
\[
L=\max\left\{\mu,
\max_{i\in[M],\,K\in\mathcal C_{H,\rho}}
\|\nabla^2J_i(K)\|_{\mathrm{op}}\right\}<\infty.
\]
Here, $H=2(J(K_1)+1/4)$ and $\mu$ is the gradient domination coefficient from Lemma~\ref{PL_lem} (for a detailed definition of $\mathcal C_{H,\rho}$ and the operator norm, please refer to Appendix~\ref{pf_3.2}). The following theorem is  one of our main results.

\begin{theorem}[Linear convergence of FedLinLQR]\label{thm_Fedlin}
Assume Assumption~\ref{assump_Hete_bd}.
Then Algorithm~\ref{alg:fedlin-lqr} with stepsize $0<\eta\le\frac1{6L}$ satisfies $U_i^{t,j}, K^t\in\mathcal S$ for all $i\in[M]$, $0\le t<T$, and $0\le j\le E_t$.
Moreover, it exhibits the rate
\[
J(K^t)-J(K^\star)
\le(1-\eta\mu)^t\bigl(J(K_1)-J(K^\star)\bigr)
\qquad \text{for all }0\le t\le T,
\]
where $1-\eta\mu \in (0,1)$.
\end{theorem}
To the best of our knowledge, this is the first global convergence guarantee addressing client drift in the federated LQR problem. Note that if $E_t=1$ for all $t$, FedLinLQR reduces to centralized policy gradient descent like FedLQR.

Although Theorem~\ref{thm_Fedlin} guarantees the global linear convergence of FedLinLQR, the method incurs additional communication cost compared to FedLQR as in Algorithm~\ref{alg:fedlin-lqr}. This requirement is a limitation given the privacy concerns and communication constraints of federated learning. In the next subsection, we propose another method that avoids this additional communication cost.

\subsection{FedSplitLQR}\label{subsec_3.3}

Motivated by \cite{pathak2020fedsplit}, we consider the following FedSplitLQR framework.

First, for a given real-valued function $f$ and constant $\eta>0$, define the proximal operator by
\[\text{prox}_{\eta f}(z) = \argmin_{x\in\operatorname{dom} f}\left\{\eta f(x)+\frac{1}{2}\|z-x\|^2\right\}.\]

Then, applying the operator splitting scheme to the LQR problem 
gives the following form of iteration:
\begin{align*}
    K^t = \frac{1}{M}\sum^M_{i=1}K^t_i \qquad 
    U^t_i \in \text{prox}_{\eta J_i}(2K^t-K^t_i), \qquad K^{t+1}_{i}= K^{t}_{i}+\alpha(U^t_i-K^t)
\end{align*}
for $i \in [M]$ and $0\le t<T$. Next, to approximately solve the proximal subproblem for $U^t_i$, we run policy gradient descent with stepsize $1/2$ as follows:
\begin{align*}
    U_i^{j+1}=U_i^j-\frac{1}{2}\left.\nabla \left(\eta J_i(U)+\frac{1}{2}\|U-V_i\|_F^2\right)\right|_{U=U_i^j}=U_i^j-\frac{1}{2}\eta \nabla J_i(U_i^j)-\frac{1}{2}(U_i^j-V_i),
\end{align*}
for $0 \le j < E_t$, where $V_i= 2K^t-K^t_i$.  Then,  we have the following FedSplitLQR algorithm.

\begin{algorithm}[H]
    \SetAlgoNoLine
    \nointerlineskip\hrule height 0.4pt
    \vspace{2pt}
    \caption{FedSplit for the LQR problem}
    \label{alg:fedsplit-lqr}
    \vspace{2pt}
    \nointerlineskip\hrule height 0.4pt
    \vspace{3pt}

    \KwIn{$K^0 \in \cS$, $\eta>0$,
    $T, \{E_t\}^{T-1}_{t=0}$, $\alpha \in (0,2)$.}
    \KwOut{$K^T$}

    $K_i^0=K_1$ for all $i=1,\dots,M$\;

    \For{$t=0,\dots,T-1$}{
        \For{$i \in [M]$}{
            $V_i^t=2K^t-K_i^t$\;

            $U_i^{t,0}=K^{t}$\;

            \For{$n=0,\dots,E_t-1$}{
                $U_i^{t,n+1}
                =U_i^{t,n}
                -\frac{\eta}{2} \nabla J_i(U_i^{t,n})
                -\frac12(U_i^{t,n}-V_i^t)$\;
            }

            $K_i^{t+1}=K_i^t+\alpha(U^{t,E_t}_i-K^t)$\;
            
            Agent $i$ sends $K_i^{t+1}$ to the central server\;
        }
                The server computes and broadcasts
        $K^{t+1}=\frac{1}{M}\sum_{i=1}^M K_i^{t+1}$\;
    }

    \vspace{2pt}
    \nointerlineskip\hrule height 0.4pt
\end{algorithm}
As Algorithm~\ref{alg:fedsplit-lqr} shows,  FedSplitLQR does not require additional communication and therefore shares the same communication cost per round as FedLQR.

For the linear convergence of FedSplit, for the given $\alpha\in(0,2)$ and $K_1\in\cS$, define
\[\kappa=\min\{\alpha/2, 2-\alpha\}, \qquad G_0=\left(\frac{1}{M}\sum_{i=1}^M\|\nabla J_i(K_1)-\nabla J(K_1)\|^2_F \right)^{1/2}.\]
As in the FedLin case, we also define \[  L=\max\left\{\mu,
\max_{i \in [M],\,K\in\mathcal C_{ H,\rho}}
\|\nabla^2J_i(K)\|_{\mathrm{op}}\right\},
\]
where $H=(M+1)(J(K_1)+1/4)+\frac{MG_0^2}{\mu}$.   Then, we have the following linear convergence theorem of FedSplitLQR.
\begin{theorem}[Linear convergence of FedSplitLQR]\label{thm_fedsplit}
Assume Assumption~\ref{assump_Hete_bd}.
Then Algorithm~\ref{alg:fedsplit-lqr} with stepsize
    \[0<\eta\le \min\left\{\frac{\kappa}{8\alpha L}, \left(\frac{\kappa}{160\alpha L^2G_0^2}\right)^{1/3}\right\},\] 
 satisfies $K^t, U^{t,j}_i\in\mathcal S$ for all $0\le t\le T$,  $i\in[M]$, and $0\le j\le E_t$.
Moreover, the Lyapunov function
\[\mathcal{V}_t=J(K^t)-J(K^\star)+\frac{20\alpha\eta L^2}{\kappa}D^2_t,\]
where $D_t=\left(\frac1M\sum_{i=1}^M\|v_{i,t}\|_F^2\right)^{1/2}$ and $v_{i,t}
=
K_i^t-K^t
+\eta\left(
\nabla J_i(K^t)
-\nabla J(K^t)
\right),$
satisfies
\[\mathcal{V}_{t+1} \le \left(1-\frac{\alpha \eta \mu}{2}\right)\mathcal{V}_{t}\qquad(0\le t<T),\]
and this implies the rate \[J(K^t)-J(K^\star) \le  \left(1-\frac{\alpha \eta \mu}{2}\right)^t\left(J(K_1)-J(K^\star)
+\frac{20\alpha\eta^3L^2G_0^2}{\kappa}\right),
\qquad 0\le t\le T.
\]
where $q=1-\frac{\alpha\eta\mu}{2}\in(0,1)$.
\end{theorem}
For the proof, we analyze a Lyapunov function $\cV_t$ in Theorem~\ref{thm_fedsplit} that combines the objective gap with the squared tracking error $D_t^2$, where $D_t$ measures the discrepancy between the local and global iterates.
Notably, by showing that this Lyapunov function decreases at a linear rate, we can prove stability and linear convergence simultaneously. So, compared to the FedLin bound in Theorem~\ref{thm_Fedlin}, FedSplitLQR has an additional term in the upper bound that comes from the initial tracking error $D_0$.

\section{Numerical results}\label{sec_numeric}
In this section, we run FedLQR, FedLin, and FedSplit for the following heterogeneous dynamics.
\subsection{Scalar dynamics}
We consider two scalar systems
$x_{i,s+1}=a_i x_{i,s}+b_i u_{i,s}+w_s$, $i\in\{1,2\}$, with
$(a_1,b_1)=(0.2,2)$, $(a_2,b_2)=(0.5,0.4)$, and
$w_s\sim\mathcal N(0,1)$.
We set $Q=1$, $R=0.01$, and $K_1=0.1$. The optimal controller for these dynamics  is $K^\star \approx 0.163123$.

\begin{figure}[h]
    \centering\includegraphics[width=1\linewidth]{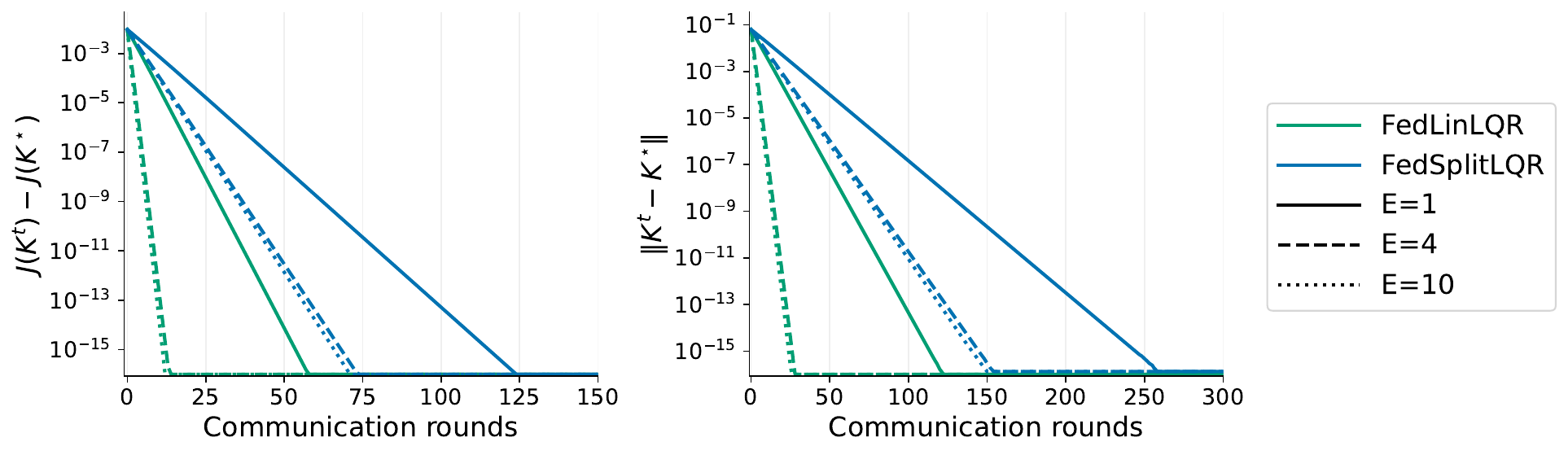}
    \vspace{-.15in}
    \caption{Effect of the number of local updates on the convergence of FedLinLQR and FedSplitLQR in terms of the cost gap (left) and controller error (right).  }
    \label{fig:fedsplit_fedlin}
    \vspace{-0.15in}
\end{figure}

For both FedLinLQR and FedSplitLQR, we use a constant local stepsize
of $0.05$, and we set $\alpha=1$ for FedSplitLQR.
As Figure~\ref{fig:fedsplit_fedlin} shows, both methods  converge
to the global minimizer, unlike FedLQR in Figure~\ref{fig:client_drif}. Particularly, FedLinLQR converges faster than FedSplitLQR, and
 as the number of local updates increases, both methods
converge faster.

\subsection{Perturbed dynamics} 

Following the experiments in \cite[Section~9]{wang2023model}, we define the nominal reference dynamics
\[
A_0 =
\begin{bmatrix}
1.20 & 0.50 & 0.40 \\
0.01 & 0.75 & 0.30 \\
0.10 & 0.02 & 1.50
\end{bmatrix},
\quad
B_0 = I_3,
\quad
Q = 2I_3,
\quad \text{and} \quad
R = \frac{1}{2}I_3,
\]
where $I_3$ is the $3\times3$ identity matrix.
Set $M=30$ and $K_1=0.8A_0$. With independent random variables
$\gamma_1^{(i)} \sim \mathcal{U}(0,\epsilon/2)$ and
$\gamma_2^{(i)} \sim \mathcal{U}(0,\epsilon/2)$, we generate perturbed systems
\[
A^{(i)} = A_0 + \gamma_1^{(i)} I_3
\quad \text{and} \quad
B^{(i)} = B_0 + \gamma_2^{(i)} I_3,
\]
for $i \in [M]$.

\begin{figure}[H]
    \centering
    \includegraphics[width=\linewidth]{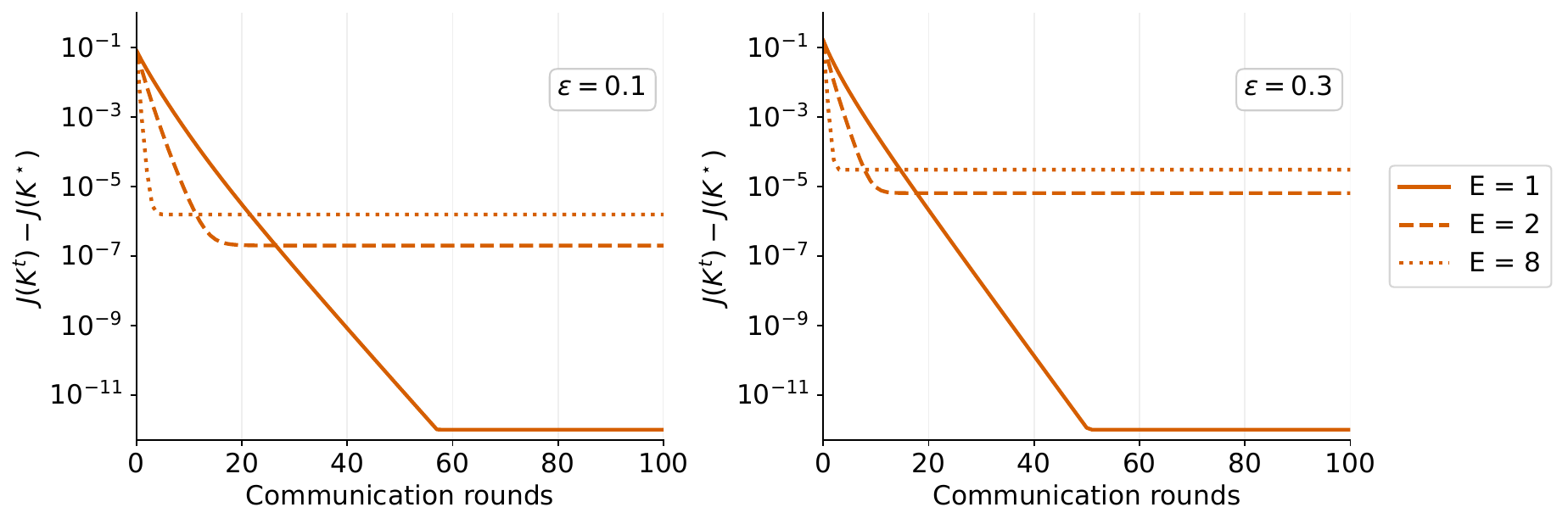}

    \includegraphics[width=\linewidth]{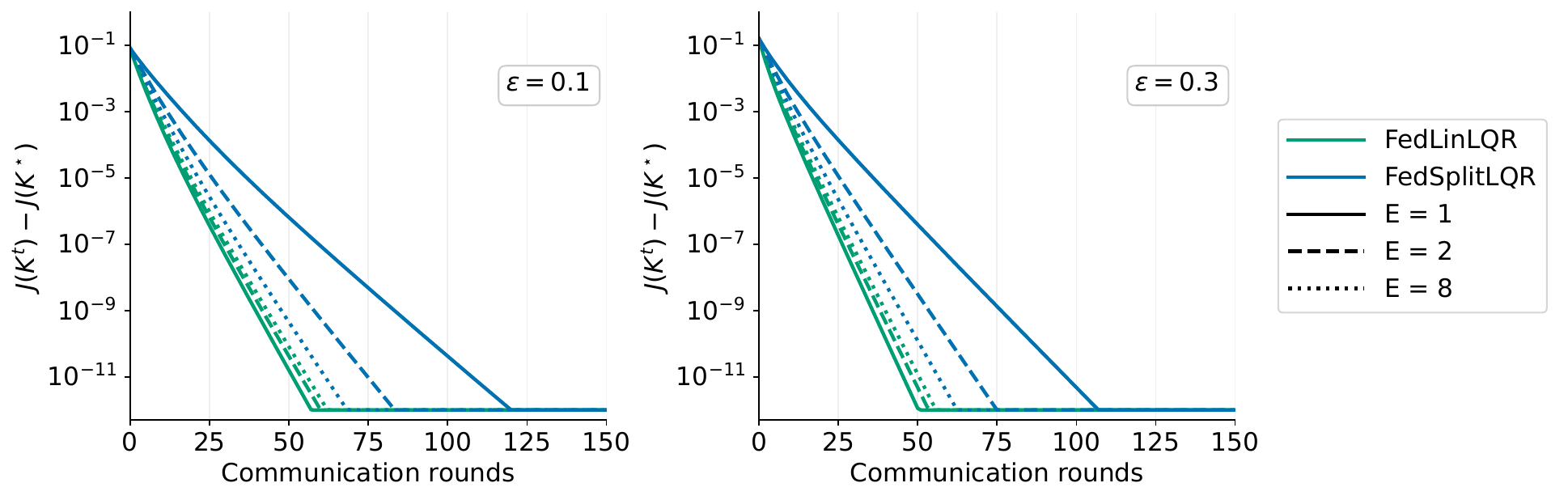}

    \caption{Effect of the number of local updates and the heterogeneity bound on the convergence of FedLQR (top),  FedLinLQR, and FedSplitLQR (bottom).}
    \label{fig:comparison_random}
    \vspace{-0.15in}
\end{figure}

For the experiments, we use a common local stepsize of $0.03$,
set $\eta_g=1$ for FedLQR, and set $\alpha=1$ for FedSplitLQR.
As Figure~\ref{fig:comparison_random} shows, FedLQR tends to converge
to a suboptimal controller, with a larger optimality gap as the number
of local updates $E$ and the heterogeneity bound $\epsilon$ increase.
In contrast, FedLinLQR and FedSplitLQR appear to converge to the
globally optimal controller for all cases. 
\section{Conclusion}
In this work, we proposed FedLinLQR and FedSplitLQR to address client drift in federated LQR. Under an explicit bound on system heterogeneity, we established linear convergence toward a globally optimal controller. Notably, FedSplitLQR has the same communication cost as FedLQR, and its global convergence was proved using a novel Lyapunov function analysis. One possible future research direction is to extend the analysis to trajectory-based gradient estimates, which requires controlling stochastic error. Establishing convergence under less restrictive heterogeneity conditions would also be an interesting direction from the perspective of more practical applications.

\newpage

\bibliography{main}

\newpage
\setcounter{section}{0}
\setcounter{subsection}{0}
\renewcommand{\thesection}{\Alph{section}}
\renewcommand{\theHsection}{appendix.\Alph{section}}

\section{Preliminaries}
In this section, we introduce the facts from prior works that are used in our proof. 
\begin{fact}[\cite{fazel2018global}: Derivatives and performance difference lemma]
\label{fact_1}
For fixed $(A,B)$ and
$K\in\cS=\{K:\rho(A-BK)<1\}$,
\[
J(K)=\operatorname{Tr}(P_K\Sigma_0),
\qquad
\nabla J(K)=2E_K\Sigma_K,
\]
where $C_K=A-BK$,
\begin{align*}
    P_K&=Q+K^\top RK+C_K^\top P_KC_K,\\
    \Sigma_K&=\Sigma_0+C_K\Sigma_KC_K^\top,\\
    H_K&=R+B^\top P_KB,
    \qquad E_K=H_KK-B^\top P_KA.
\end{align*}
Also, for $K,K'\in\cS$,
\begin{align*}
    J(K)-J(K')
    &=2\operatorname{Tr}\bigl(
        \Sigma_{K'}(K-K')^\top E_K\bigr)-\operatorname{Tr}\bigl(
        \Sigma_{K'}(K-K')^\top
        (R+B^\top P_KB)(K-K')\bigr)\\
    &=\bigl\langle
        \nabla J(K)\Sigma_K^{-1}\Sigma_{K'},K-K'
      \bigr\rangle_F
      -\operatorname{Tr}\bigl(
        \Sigma_{K'}(K-K')^\top H_K(K-K')\bigr).
\end{align*}
\end{fact}
\begin{fact}[\cite{bu2019lqr}: Sublevel compactness and analyticity]\label{fact_2}
For fixed $Q,R,\Sigma_0$, the maps $J(K)$, $P_K$, and
$\Sigma_K$ are jointly real analytic in $(K,A,B)$ on
$\{(K,A,B):\rho(A-BK)<1\}$.
For fixed $(A,B)$, every sublevel set
$\{K\in\cS:J(K)\le C\}$ with finite $C$ is compact and
contained in $\cS$.
\end{fact}

\section{Omitted proofs in subsection~\ref{subsec:3.1} }\label{pf_3.1}

 We start from given nominal reference dynamics satisfying the following assumption. 

\begin{assumption}\label{stab_nomi}
For given reference dynamics $(A_1,B_1)$,    let
\[\mathcal{S}_1 = \{K:\rho(A_1-B_1K)<1 \}  .\]
Then, $\cS_1\neq \emptyset$.
\end{assumption}

For $K_1 \in \cS_1$, let 
\[\cC =\{K  \in \cS_1 :J_1(K)\le M (J_1(K_1)+1)\}.\]  For $K\in \cC$, let $X_K\succ0$ be the unique solution of the Lyapunov equation $X_K -(A_1-B_1K)^\top X_K (A_1-B_1K)=I$. Then, define the following constants
\[p_\cC = \max_{K\in \cC}\|X_K\|_2, \qquad  a_\cC=\max_{K\in \cC}\|A_1-B_1K\|_2,  \qquad \kappa_\cC = \max_{K\in \cC}\{1,\|K\|_2\}. \] Note that these are all finite since $\cC$ is compact. Also, define
\[\bar{\delta}= \frac{\sqrt{a^2_\cC+1/(2p_\cC)}-a_\cC}{\kappa_\cC}>0,\qquad  \cD =\{(A,B): \|A-A_1\|_2+\|B-B_1\|_2 \le \bar{\delta}\}. \]
Then, the following lemmas hold.
\begin{lemma}\label{lem_stab}
    Every dynamics in the compact set $\cD$ is stabilized by every policy in $\cC$.
\end{lemma}
\begin{proof} For $K \in \mathcal{C}$ and $(A,B)\in \mathcal{D}$, let $C^1_K=A_1-B_1K$ and $D = (A - A_1) - (B - B_1)K$. Then
$\|D\|_2 \leq \kappa_\cC \bar{\delta}$, and
\begin{align*}
(A - BK)^\top X_K (A - BK) - X_K &= (C^1_K+D)^\top X_K(C^1_K+D)-(C^1_K)^\top X_KC^1_K-I
\\& \preceq \|(C^1_K+D)^\top X_K(C^1_K+D)-(C^1_K)^\top X_KC^1_K\|_2 I - I
\\& \preceq -\frac{1}{2} I,
\end{align*}
since
\begin{align*}
\|(C^1_K)^\top X_K D + D^\top X_K C^1_K+ D^\top X_K D\|_2 &\leq \|X_K\|_2 \left(2\|C^1_K\|_2\|D\|_2 + \|D\|_2^2\right) \\
&\leq p_{\cC} \left(2a_{\cC}\|D\|_2 + \|D\|_2^2\right)
\leq \frac{1}{2}.
\end{align*}
 Since $X_K\succ0$, this strict Lyapunov inequality implies stability of $K$ for every model in $\cD$.

\end{proof}

\begin{lemma}\label{lem_rho}
Let $\theta=(A,B)$ and $\cS_\theta=\{K:\rho(A-BK)<1\}$. Then, there exists $\rho>0$ such that
\[\cC_\rho=\{K : \text{dist}(K, \cC) \le \rho \} \subset \bigcap_{\theta\in\cD}\cS_\theta,\]
where $\text{dist}(K, \cC)= \inf_{K'\in \cC} \|K-K'\|_F$.
\end{lemma}
\begin{proof}
    First, since the spectral radius is continuous and $\cD$ is compact, $\max_{(A,B) \in \cD}\rho(A-BK)$ is continuous with respect to $K$. Since the maximum is attained, $\{K:\max_{(A,B) \in \cD}\rho(A-BK)<1\}=\bigcap_{\theta\in\cD}\cS_\theta$ is open. Then, since $\cC$ is compact and contained in this open set, the existence of $\rho>0$ is guaranteed. 
\end{proof}

\begin{lemma}[Bounds of derivatives]\label{lem_bd_der}
For $\theta=(A,B)\in\cD$, define
$T_\theta(K,L)=\Sigma_\theta(K)^{-1}\Sigma_\theta(L)$.
Then there exist finite positive constants
$C_0,C_1,C_\Sigma,G,A_T,B_T$ such that
\begin{align*}
    C_0
    &\ge
    \sup_{(\theta,K)\in\cD\times\cC}
    \|D_\theta J_\theta(K)\|_{\mathrm{op}},
    &
    C_1
    &\ge
    \sup_{(\theta,K)\in\cD\times\cC}
    \|D_\theta\nabla J_\theta(K)\|_{\mathrm{op}},
    \\
    C_\Sigma
    &\ge
    \sup_{(\theta,K)\in\cD\times\cC}
    \|D_\theta\Sigma_\theta(K)\|_{\mathrm{op}},
    &
    G
    &\ge
    \sup_{(\theta,K)\in\cD\times\cC}
    \|\nabla J_\theta(K)\|_F,
    \\
    A_T
    &\ge
    \sup_{(\theta,K,L)\in\cD\times\cC\times\cC}
    \|D_\theta T_\theta(K,L)\|_{\mathrm{op}},
    &
    B_T
    &\ge
    \sup_{(\theta,K,L)\in\cD\times\cC_\rho\times\cC}
    \|D_KD_\theta T_\theta(K,L)\|_{\mathrm{op}}.
\end{align*}
Moreover, for any $0<\delta\le\bar{\delta}$, if $
\max_{i \in [M]}
\bigl(\|A_i-A_1\|_2+\|B_i-B_1\|_2\bigr)
\le\delta$,
then, for $K,L\in\cC$,
\begin{align*}
    |J_i(K)-J_1(K)|
    &\le C_0\delta,
    &
    \|\nabla J_i(K)-\nabla J_1(K)\|_F
    &\le C_1\delta,
    \\
    \|\Sigma_i(K)-\Sigma_1(K)\|_2
    &\le C_\Sigma \delta,
    &
    \|T_i(K,L)-T_1(K,L)\|_2
    &\le C_T\delta\|K-L\|_F,
\end{align*}
where $C_T=\max\{B_T,A_T/\rho\}$.
\end{lemma}

We first clarify that $D_\theta$ denotes differentiation with
respect to $\theta=(A,B)$, $\nabla J_\theta$ denotes the
Frobenius gradient with respect to $K$, and $D_K$ denotes
differentiation with respect to the first policy argument.
For  $\Delta\theta=(\Delta A,\Delta B)$, write
$\|\Delta\theta\|_\theta
=\|\Delta A\|_2+\|\Delta B\|_2.$ Then,
the derivative norms are operator norms defined by
\[
\|D_\theta f\|_{\mathrm{op}}
=
\sup_{\|\Delta\theta\|_\theta\le1}
\|D_\theta f[\Delta\theta]\|_{\mathrm{out}},
\]
where $\|\cdot\|_{\mathrm{out}}$ is the absolute value for
$J_\theta$, the Frobenius norm for $\nabla J_\theta$, and
the spectral norm for $\Sigma_\theta$ and $T_\theta$.
For the mixed derivative, the norm is
\[
\|D_KD_\theta T_\theta(K,L)\|_{\mathrm{op}}
=
\sup_{\substack{\|H\|_F\le1\\
                 \|\Delta\theta\|_\theta\le1}}
\left\|
\bigl(D_KD_\theta T_\theta(K,L)[H]\bigr)
[\Delta\theta]
\right\|_2.
\]

\begin{proof} Boundedness of the derivatives follows from compactness of
the domains and analyticity of the functions
(Fact~\ref{fact_2} and Lemma~\ref{lem_rho}).
Here $\Sigma_\theta(K)\succ0$, so its inverse, and hence
$T_\theta$, is also analytic.
The first three inequalities follow by integrating
directional derivatives along the segment between
$\theta_1$ and $\theta_i$, which lies in $\cD$ by convexity.

For the last inequality, let
$R_i(K,L)=T_i(K,L)-T_1(K,L)$.
Since $T_i(L,L)=T_1(L,L)=I$, we have $R_i(L,L)=0$.
Integration with respect to $\theta$ gives
\[
\|D_KR_i(K',L)[H]\|_2
\le B_T\delta\|H\|_F
\]
for every $K'\in\cC_\rho$, $L\in\cC$, and policy direction $H$.

Fix $K,L\in\cC$.
If $\|K-L\|_F\le\rho$, the segment
$L+s(K-L)$, $s\in[0,1]$, lies in $\cC_\rho$.
Since $R_i(L,L)=0$, integration with respect to the first
policy argument gives
\begin{align*}
\|R_i(K,L)\|_2
&=
\left\|
\int_0^1
D_KR_i(L+s(K-L),L)[K-L]\,ds
\right\|_2\\
&\le B_T\delta\|K-L\|_F.
\end{align*}
If $\|K-L\|_F>\rho$, integration with respect to $\theta$,
using $K,L\in\cC$, gives
\[
\|R_i(K,L)\|_2
\le A_T\delta
\le \frac{A_T}{\rho}\delta\|K-L\|_F.
\]
Combining the two cases proves the last inequality.
\end{proof}

\begin{lemma}\label{Hete_lem}
 Under Assumption~\ref{assump_Hete_bd}, $\{K \in \cS: J(K) \le J(K_1)+\frac{1}{4}\}\subset \cC \subset \cS$, and $J$ has a global minimizer $K^\star\in\cC$ on $\cS$. 
\end{lemma}
\begin{proof}
Since $\delta\le\bar{\delta}$, Lemma~\ref{lem_stab} gives $\cC\subset\cS$. Since $C_0 \delta \le \frac{1}{2}$,
\[
J(K_1)+\frac{1}{4}
\le J_1(K_1)+C_0\delta+\frac{1}{4}
< J_1(K_1)+1,
\]
where the first inequality follows from Lemma~\ref{lem_bd_der}. Together with $J_1(K)\le MJ(K)$ for $K\in\cS$, this gives $\{K \in \cS: J(K) \le J(K_1)+\frac{1}{4}\}\subset \cC$. If $K\in\cS\setminus\cC$, then $J(K) \ge J_1(K)/M > J_1(K_1)+1 > J(K_1)$. Thus, by compactness of $\cC$ and continuity of $J$, $J$ attains a minimizer $K^\star$ on $\cC$, and it is a global minimizer on $\cS$.
\end{proof}

\subsection{Proof of Lemma~\ref{PL_lem}}

Based on the previous results, we now prove the following gradient domination lemma.
\begin{proof}
First, for $K\in\cC$ and $K^\star\in\cC$ from Lemma~\ref{Hete_lem}, Fact~\ref{fact_1} gives
\begin{align*}
    &J(K)-J(K^\star) \\&= \frac{1}{M}\left\langle \sum^M_{i=1} \nabla J_i(K)T_i(K,K^\star), K-K^\star \right\rangle_F-\frac{1}{M}\sum^M_{i=1}\text{Tr}(\Sigma_i(K^\star)(K-K^\star)^\top H_i(K)(K-K^\star))
\end{align*}
For the first term, 
\[\frac{1}{M}\sum^M_{i=1}\nabla J_i(K)T_i(K,K^\star)=\nabla J(K)T_1(K,K^\star)+\frac{1}{M}\sum^M_{i=1} \nabla J_i(K)(T_i(K,K^\star)-T_1(K,K^\star)) \]
and by Lemma~\ref{lem_bd_der},
\[\left\|\frac{1}{M}\sum^M_{i=1} \nabla J_i(K)(T_i(K,K^\star)-T_1(K,K^\star))\right\|_F \le GC_T\delta\|K-K^\star\|_F. \]
Also, since $aI \preceq H_i(K)$ for all $i$,
\[\text{Tr}(\Sigma_i(K^\star)(K-K^\star)^\top H_i(K)(K-K^\star))\ge a \text{Tr}(\Sigma_i(K^\star)(K-K^\star)^\top(K-K^\star)),\]
and, again by Lemma~\ref{lem_bd_der}, we have $\Sigma_i(K^\star) \succeq \Sigma_1(K^\star)-C_\Sigma \delta I$. Combining those, we get
\[\frac{1}{M}\sum^M_{i=1}\text{Tr}(\Sigma_i(K^\star)(K-K^\star)^\top H_i(K)(K-K^\star)) \ge a \|(K-K^\star)\Sigma^{1/2}_1(K^\star) \|^2_F-a C_\Sigma \delta \|K-K^\star\|^2_F.\]
Substituting the two inequalities, using the Cauchy--Schwarz inequality, and combining them with the fact that $\sigma\|K-K^\star\|^2_F \le \|(K-K^\star)\Sigma^{1/2}_1(K^\star)\|^2_F$, we get 
\[J(K)-J(K^\star) \le \langle \nabla J(K) T_1(K, K^\star),K-K^\star \rangle_F-w \|(K-K^\star)\Sigma^{1/2}_1(K^\star) \|^2_F.\]
Lastly, using $\langle A,B \rangle_F-w\|B\|^2_F \le \|A\|^2_F/(4w)$ for $w>0$, $\|ABC\|_F\le\|A\|_F\|B\|_2\|C\|_2$, the definition of $q_\cC$, and $\Sigma_1(K)\succeq\Sigma_0\succeq\sigma I$, we get
\[J(K)-J(K^\star) \le \frac{\|\nabla J(K) \Sigma^{-1}_1(K)\Sigma_1(K^\star)^{1/2}\|^2_F}{4w} \le \frac{q_\cC}{4w\sigma^2}\|\nabla J(K)\|^2_F.\]
\end{proof}
\section{Omitted proof of subsection~\ref{subsec_3.2}}\label{pf_3.2}

We first define $\mathcal C_{H} = \{K\in \cS : J(K) \le H\}$, and
\[ \mathcal C_{H,\rho}
=\{K:\operatorname{dist}_F(K,\mathcal C_{ H})\le\rho\}
\subset\mathcal S, \qquad L=\max\left\{\mu,
\max_{i \in [M],\,K\in\mathcal C_{ H,\rho}}
\|\nabla^2J_i(K)\|_{\mathrm{op}}\right\}<\infty,
\]
where $H=2(J(K_1)+1/4)$, $\mu$ is from Lemma~\ref{PL_lem}, $\rho>0$ is chosen so that the inclusion holds, and the operator norm is induced by the Frobenius norm. We note that such a $\rho$ exists by Fact~\ref{fact_2} and the argument of Lemma~\ref{lem_rho}. 
\subsection{Proof of Theorem~\ref{thm_Fedlin}}
\begin{proof}
First, note that Lemmas~\ref{Hete_lem} and~\ref{PL_lem} guarantee a global
minimizer $K^\star$ and the gradient domination lemma with constant
$\mu$ on $\mathcal C$. Since
$\mathcal C_{H/2}\subset\mathcal C$, this inequality holds on
$\mathcal C_{H/2}$. Fact~\ref{fact_2}, applied to each $J_i$, gives compactness of
$\mathcal C_{H}\subset\mathcal S$.
The Hessian bound also holds for $J$, since its Hessian is the
average of the agent Hessians. Put $x=\eta L\le1/6$.
First, we prove that
\[
\|\nabla J(K)\|_F^2
\le2L\bigl(J(K)-J(K^\star)\bigr)
\le LH
\qquad(K\in\mathcal C_{H/2}).
\]
Consider $K_s=K-s\nabla J(K)/L$, $0\le s\le1$.
Suppose this segment leaves $\cC_H$. Then compactness gives a first boundary point $K_{s'}$ with $J(K_{s'})=H$.
For $0\le s\le s'$, the smoothness inequality gives
\begin{align*}
J(K_s) &\le J(K)
+\langle\nabla J(K),K_s-K\rangle_F
+\frac L2\|K_s-K\|_F^2 \\&\le J(K)
-\frac{s(1-s/2)}L\|\nabla J(K)\|_F^2
<H,
\end{align*}
contradicting $J(K_{s'})=H$. Thus the segment lies in $\cC_H\subset\cS$, and applying the same inequality at $s=1$ with $J(K_1)\ge J(K^\star)\ge0$ proves the bound.

Let $S=\sqrt{LH}\ge\|\nabla J(K)\|_F$ for $K\in\mathcal C_{H/2}$.
For every $K\in\mathcal C_{H/2}$, we claim that
\[
\{Y:\|Y-K\|_F\le 2\eta S\}
\subset\mathcal C_H.
\]
Again, as in the previous argument, consider $K_s=K+sD$, $0\le s\le1$, with $\|D\|_F\le2\eta S$. Up to a possible first exit from $\cC_H$, the smoothness inequality gives
\begin{align*}
J(K_s)
&\le J(K)+S\|sD\|_F+\frac{L}{2}\|sD\|_F^2\\
&\le H/2+2\eta S^2+\frac L2(2\eta S)^2\\
&=H/2+(4x+4x^2)H/2
\le\frac{16}{9}H/2<H.
\end{align*}
This excludes a first exit and proves the claim.

For stability of the local updates of FedLin, we now prove
\[K^t\in\mathcal C_{H/2} \qquad
\|U_i^{t,j}-K^t\|_F\le2j\eta/E_t\|\nabla J(K^t)\|_F
\qquad(0\le j\le E_t)
\]
by induction on $t$ and $j$. The inclusion $K_1\in\mathcal C_{H/2}$ holds by definition. Suppose $K^t\in\mathcal C_{H/2}$.
The assertion holds at $j=0$. If it holds at $j<E_t$, then
$\|U_i^{t,j}-K^t\|_F\le2\eta\|\nabla J(K^t)\|_F\le2\eta S$.
The previous claim ensures that the segment from
$K^t$ to $U_i^{t,j}$ lies in $\mathcal C_H$, and hence
\[
\|\nabla J_i(U_i^{t,j})-\nabla J_i(K^t)\|_F
\le L\|U_i^{t,j}-K^t\|_F.
\]
By the update rule, we get
\[
\begin{aligned}
\|U_i^{t,j+1}-K^t\|_F
&\le\|U_i^{t,j}-K^t\|_F
+\eta/E_t\bigl(\|\nabla J(K^t)\|_F+L\|U_i^{t,j}-K^t\|_F\bigr)\\
&\le2j\eta/E_t\|\nabla J(K^t)\|_F+\eta/E_t(1+2x)\|\nabla J(K^t)\|_F\\
&\le2(j+1)\eta/E_t\|\nabla J(K^t)\|_F.
\end{aligned}
\]
Thus all local policies lie in the ball of radius $2\eta S$
around $K^t$. Their average $K^{t+1}$ and the segment from
$K^t$ to $K^{t+1}$ also lie in this ball and hence in $\cC_H\subset\cS$.

Now, define
\[
e_t=\frac1{ME_t}\sum_{i=1}^M\sum_{j=0}^{E_t-1}
\bigl(\nabla J_i(U_i^{t,j})-\nabla J_i(K^t)\bigr).
\]
Summing the local updates and averaging over agents yields
\[
K^{t+1}=K^t-\eta\bigl(\nabla J(K^t)+e_t\bigr),
\]
and we have
\[
\begin{aligned}
\|e_t\|_F&\le \frac1{ME_t}\sum_{i=1}^M\sum_{j=0}^{E_t-1}
\|\nabla J_i(U_i^{t,j})-\nabla J_i(K^t)\|_F\\
&\le\frac{L}{ME_t}
\sum_{i=1}^M\sum_{j=0}^{E_t-1}\|U_i^{t,j}-K^t\|_F\\
&\le2\eta L\|\nabla J(K^t)\|_F
\\&\le\frac13\|\nabla J(K^t)\|_F,
\end{aligned}
\]
where the second-to-last inequality follows from the induction bound. Also, smoothness along the stable server segment gives
\[
\begin{aligned}
J(K^{t+1})&\le J(K^t)
+\langle\nabla J(K^t),K^{t+1}-K^t\rangle_F
+\frac L2\|K^{t+1}-K^t\|_F^2\\
&= J(K^t)-\eta\|\nabla J(K^t)\|_F^2
-\eta\langle\nabla J(K^t),e_t\rangle_F
+\frac{L\eta^2}{2}\|\nabla J(K^t)+e_t\|_F^2\\
&\le J(K^t)-\frac{2\eta}{3}\|\nabla J(K^t)\|_F^2
+\frac{8L\eta^2}{9}\|\nabla J(K^t)\|_F^2\\
&\le J(K^t)-\frac{14\eta}{27}\|\nabla J(K^t)\|_F^2
\\&\le J(K^t)-\frac\eta2\|\nabla J(K^t)\|_F^2,
\end{aligned}
\]
where the second inequality follows from the preceding bound on $\|e_t\|_F$.

Consequently, $J(K^{t+1})\le J(K^t)\le H/2$.
Together with joint stability, this gives
$K^{t+1}\in\mathcal C_{H/2}$ and closes the induction.

Finally, we have
\[
\begin{aligned}
J(K^{t+1})-J(K^\star)
&\le J(K^t)-J(K^\star)
-\frac{\eta}{2}\|\nabla J(K^t)\|_F^2\\
&\le J(K^t)-J(K^\star)
-\eta\mu\bigl(J(K^t)-J(K^\star)\bigr)\\
&=(1-\eta\mu)\bigl(J(K^t)-J(K^\star)\bigr),
\end{aligned}
\]
where the first inequality follows from the preceding descent inequality and the second inequality follows from the gradient domination lemma. Since $0<\eta\mu\le1/6$, iteration proves the claimed rate.
\end{proof}
\section{Omitted proof of subsection~\ref{subsec_3.3}}
We define 
$\mathcal C_{H} = \{K\in \cS : J(K) \le H\}$ and
\[ \mathcal C_{H,\rho}
=\{K:\operatorname{dist}_F(K,\mathcal C_{ H})\le\rho\}
\subset\mathcal S, \qquad L=\max\left\{\mu,
\max_{i \in [M],\,K\in\mathcal C_{ H,\rho}}
\|\nabla^2J_i(K)\|_{\mathrm{op}}\right\},
\]
where $H=(M+1)(J(K_1)+1/4)+\frac{MG_0^2}{\mu}$, $\mu$ is from Lemma~\ref{PL_lem}, $\rho>0$ is chosen so that the inclusion holds, and the operator norm is induced by the Frobenius norm. 
\subsection{Proof of Theorem~\ref{thm_fedsplit}}
\begin{proof} 
Let $\hat{H}=J(K_1)+\frac{1}{4}$. By the same argument as in the proof of Theorem~\ref{thm_Fedlin}, we have
\begin{align*}
\|\nabla J(K)\|_F^2
\le 2L[J(K)-J(K^\star)]
\le 2L\hat{H}
\qquad \forall K\in\mathcal{C}_{\hat{H}},
\end{align*}
and, for $\Lambda=4\sqrt{M}\eta(G_0+\sqrt{2L\hat{H}})$,
  \[\{K':\|K'-K\|_F\le \Lambda\}\subset \mathcal{C}_{H}, \qquad \forall K\in\mathcal{C}_{\hat{H}}. \]
Indeed, since $\eta L\le1/16$, $\sqrt M\le M$, and $L\ge\mu$, we have $\sqrt{2L\hat H}\,\Lambda+\frac L2\Lambda^2\le\frac{7M}{8}\hat H+\frac{3MG_0^2}{16\mu}<H-\hat H$. Thus the same smoothness estimate rules out a first boundary point with cost $H$.

Now, let
\[
S= \sqrt{2L\hat{H}}, \qquad x=\eta L, \qquad \overline{D}
=
\eta G_0 + \frac{5\alpha\eta xS}{\kappa}, \qquad R_t
=
\frac{D_t+\eta \|\nabla J(K^t)\|_F}{1-x}. \]
We will prove 
\[
K^t \in \mathcal{C}_{\hat{H}}, \qquad
D_t \le \overline{D}, \qquad \mathcal V_t\le \left(1-\frac{\alpha\eta\mu}{2}\right)^t\mathcal V_0,
\]
by induction. These hold at \(t=0\), since \(K_1\in\mathcal C_{\hat H}\) and \(K_i^0=K_1\) gives $D_0=\eta G_0$.
Assume these conditions hold at iteration $t$. By the previous bounds, \(\alpha x/\kappa\le1/8\), and \(x\le1/16\),
\[
R_t
\le
\frac{\eta G_0+(13/8)\eta S}{1-x}
\le
2\eta(G_0+S),
\]
which implies $\sqrt{M}R_t \le \Lambda/2$. By induction on the local index $j$, we also prove
\[
\left(\frac1M\sum_{i=1}^M\|U_i^{t,j}-K^t\|_F^2\right)^{1/2}
\le R_t
\qquad \forall j=0,\ldots,E_t,
\]
which implies that every \(U_i^{t,j}\) lies in \(\mathcal C_{H}\) and is therefore jointly stabilizing. This is because if \(U_1,\ldots,U_M\) satisfy
\[
\left(\frac1M\sum_{i=1}^M\|U_i-K^t\|_F^2\right)^{1/2}\le R_t,
\]
then for every \(i\),
\[
\|U_i-K^t\|_F^2
\le\sum_{\ell=1}^M\|U_\ell-K^t\|_F^2
\le MR_t^2,
\]
so \(\|U_i-K^t\|_F\le\sqrt M R_t\le\Lambda/2\). By the ball inclusion, the segment from \(K^t\) to \(U_i\) lies in \(\mathcal C_{H}\). Integrating the Hessian along this segment yields
\[
\|\nabla J_i(U_i)-\nabla J_i(K^t)\|_F
\le L\|U_i-K^t\|_F.
\]

Consider one local update,
\[
U_i^+
=\frac12\bigl(U_i+2K^t-K_i^t-\eta\nabla J_i(U_i)\bigr).
\]
By the definition of \(v_{i,t}\),
\[
\begin{aligned}
U_i^+-K^t
={}&\frac12(U_i-K^t)
-\frac\eta2\bigl(\nabla J_i(U_i)-\nabla J_i(K^t)\bigr)-\frac12v_{i,t}-\frac\eta2\nabla J(K^t).
\end{aligned}
\]
Then we have
\[
\begin{aligned}
\left(\frac1M\sum_{i=1}^M\|U_i^+-K^t\|_F^2\right)^{1/2}
&\le
\frac12\left(\frac1M\sum_{i=1}^M\|U_i-K^t\|_F^2\right)^{1/2}\\
&\quad+\frac\eta2
\left(\frac1M\sum_{i=1}^M
\|\nabla J_i(U_i)-\nabla J_i(K^t)\|_F^2\right)^{1/2}\\
&\quad+\frac12D_t+\frac\eta2\|\nabla J(K^t)\|_F\\
&\le
\frac{1+\eta L}{2}
\left(\frac1M\sum_{i=1}^M\|U_i-K^t\|_F^2\right)^{1/2}
+\frac12\bigl(D_t+\eta\|\nabla J(K^t)\|_F\bigr)\\
&\le\frac{1+\eta L}{2}R_t+\frac{1-\eta L}{2}R_t\\
&=R_t,
\end{aligned}
\]
where the first inequality follows from Minkowski's inequality, the second from the gradient Lipschitz bound, and the third from the definition of $R_t$. Since $U_i^{t,0}=K^t$, induction on $j$ proves the bound for all $0\le j\le E_t$. 

Then,
averaging the outer update gives
\[
K^{t+1}
=
K^t+\alpha\left(\frac1M\sum_iU_i^{t,E_t}-K^t\right).
\]
Therefore,
\[
\begin{aligned}
\|K^{t+1}-K^t\|_F
&\le
\alpha\left(\frac1M\sum_i
\|U_i^{t,E_t}-K^t\|_F^2\right)^{1/2}\\
&\le\alpha R_t
\le\Lambda.
\end{aligned}
\]
By the previous inequality and the ball inclusion, both \(K^{t+1}\) and the segment from \(K^t\) to \(K^{t+1}\) lie in $\cC_H$.

Now, for each agent, define
\[
S_{i,t}
=\sum_{j=0}^{E_t-1}2^{j-E_t}
\bigl(\nabla J_i(U_i^{t,j})-\nabla J_i(K^t)\bigr), \qquad \overline S_t=\frac1M\sum_{i=1}^M S_{i,t}, \qquad s_t=\left(\frac1M\sum_{i=1}^M\|S_{i,t}\|_F^2\right)^{1/2}.
\]
Also define \(\beta_t=1-2^{-E_t}\in[1/2,1)\). 
Then, we have
\[
\begin{aligned}
s_t
&\le
\sum_{j=0}^{E_t-1}2^{j-E_t}
\left(
\frac1M\sum_{i=1}^M
\|\nabla J_i(U_i^{t,j})-\nabla J_i(K^t)\|_F^2
\right)^{1/2}\\
&\le
L\sum_{j=0}^{E_t-1}2^{j-E_t}
\left(
\frac1M\sum_{i=1}^M\|U_i^{t,j}-K^t\|_F^2
\right)^{1/2}\\
&\le \beta_t LR_t\\
&
\le \frac{L\bigl(D_t+\eta\|\nabla J(K^t)\|_F\bigr)}{1-x},
\end{aligned}
\]
where the first inequality follows from Minkowski's inequality and the second follows from the Hessian bound. 

Since 
\[
U_i^{t,j+1}-K^t
=\frac12(U_i^{t,j}-K^t)
-\frac12\bigl(v_{i,t}+\eta\nabla J(K^t)\bigr)-\frac{\eta}{2}
\bigl(\nabla J_i(U_i^{t,j})-\nabla J_i(K^t)\bigr),
\]
iterating from $U_i^{t,0}=K^t$ gives
\[
U_i^{t,E_t}-K^t
=-\beta_t\bigl(v_{i,t}+\eta\nabla J(K^t)\bigr)-\eta S_{i,t}.
\]
This implies 
\[
K^{t+1}
=K^t-\alpha\eta\beta_t\nabla J(K^t)
-\alpha\eta(\frac1M\sum_{i=1}^M S_{i,t}),
\]
since \(\sum_i v_{i,t}=0\),
and 
\[
\begin{aligned}
K_i^{t+1}
&=K_i^t+\alpha(U_i^{t,E_t}-K^t)\\
&=K_i^t-\alpha\beta_t v_{i,t}
-\alpha\eta\beta_t\nabla J(K^t)-\alpha\eta S_{i,t}.
\end{aligned}
\]
By subtracting these equations, we have
\begin{align*}
K_i^{t+1}-K^{t+1}
&=K_i^t-K^t-\alpha\beta_t v_{i,t}
-\alpha\eta(S_{i,t}-\frac1M\sum_{\ell=1}^M S_{\ell,t})
\\& =(1-\alpha\beta_t) v_{i,t}
-\alpha\eta(S_{i,t}-\frac1M\sum_{\ell=1}^M S_{\ell,t})-\eta\bigl(\nabla J_i(K^t)-\nabla J(K^t)\bigr),
\end{align*}
where the last equality follows from the definition of $v_{i,t}$.

Then, we get
\[
\begin{aligned}
&v_{i,t+1}\\
&=K_i^{t+1}-K^{t+1}
+\eta\bigl(\nabla J_i(K^{t+1})-\nabla J(K^{t+1})\bigr)\\
&=(1-\alpha\beta_t)v_{i,t}
-\alpha\eta(S_{i,t}-\overline S_t)+\eta\Bigl(
\nabla J_i(K^{t+1})-\nabla J_i(K^t)
-\nabla J(K^{t+1})+\nabla J(K^t)
\Bigr).
\end{aligned}
\]

Then,
\[
\begin{aligned}
D_{t+1}
&=\left(\frac1M\sum_i\|v_{i,t+1}\|_F^2\right)^{1/2}\\
&\le |1-\alpha\beta_t|D_t+\alpha\eta
\left(\frac1M\sum_i\|S_{i,t}-\overline S_t\|_F^2\right)^{1/2}\\& +\eta
\left(\frac1M\sum_i\|
\nabla J_i(K^{t+1})-\nabla J_i(K^t)
-\nabla J(K^{t+1})+\nabla J(K^t)\|_F^2\right)^{1/2},
\end{aligned}
\]
by Minkowski's inequality.

For the second term, the identity for subtracting the average gives
\[
\begin{aligned}
\frac1M\sum_i\|S_{i,t}-\overline S_t\|_F^2
&=\frac1M\sum_i\|S_{i,t}\|_F^2-\|\overline S_t\|_F^2\le s_t^2,
\end{aligned}
\]
and, for the third term, the same argument gives
\begin{align*}
    \frac1M\sum_i\|
\nabla J_i(K^{t+1})-\nabla J_i(K^t)
-\nabla J(K^{t+1})+\nabla J(K^t)\|_F^2 &\le \frac1M\sum_i\|\nabla J_i(K^{t+1})-\nabla J_i(K^t)\|_F^2
\\&\le \frac{L^2}{M}\sum_i\|K^{t+1}- K^t\|_F^2,
\end{align*}
where the last inequality follows from the Hessian bound.

Finally, we have
\[
D_{t+1}
\le |1-\alpha\beta_t|D_t
+\alpha\eta s_t
+\eta L\|K^{t+1}-K^t\|_F.
\]

Since
$|1-\alpha\beta_t|\le1-\kappa$ and
$\|K^{t+1}-K^t\|_F
\le\alpha\eta\bigl(\|\nabla J(K^t)\|_F+s_t\bigr)$ by the server update and the Cauchy--Schwarz bound \(\|\overline S_t\|_F\le s_t\), we obtain
\[
\begin{aligned}
D_{t+1}
&\le(1-\kappa)D_t
+\alpha\eta(1+x)s_t
+\alpha\eta^2L\|\nabla J(K^t)\|_F\\
&\le
\left(1-\kappa+\frac{\alpha x(1+x)}{1-x}\right)D_t
+\frac{2\alpha\eta^2L}{1-x}\|\nabla J(K^t)\|_F\\
&\le
\left(1-\frac{\kappa}{2}\right)D_t
+\frac{5\alpha}{2}\eta^2L\|\nabla J(K^t)\|_F,
\end{aligned}
\]
where the second inequality follows from $s_t\le \frac{L\bigl(D_t+\eta\|\nabla J(K^t)\|_F\bigr)}{1-x}$ and the third follows from
$\frac{\alpha x(1+x)}{1-x}\le\frac{\kappa}{2}$ and
$\frac2{1-x}\le\frac52$.

Since \(D_t\le\bar D\) and \(K^t\in\mathcal C_{\hat{H}}\) by induction, we have \(\|\nabla J(K^t)\|_F\le S\), and hence
\[
\begin{aligned}
D_{t+1}
&\le\left(1-\frac{\kappa}{2}\right)\bar D
+\frac{5\alpha}{2}\eta^2LS\\
&=\bar D-\frac{\kappa}{2}\eta G_0
\le\bar D.
\end{aligned}
\]

Next, by smoothness,
\begin{align*}
J(K^{t+1})
&\le J(K^t)
+\langle\nabla J(K^t),K^{t+1}-K^t\rangle_F
+\frac L2\|K^{t+1}-K^t\|_F^2.
\end{align*}
For the linear term,
\[
\begin{aligned}
\langle\nabla J(K^t),K^{t+1}-K^t\rangle_F
&=-\alpha\eta\beta_t\|\nabla J(K^t)\|_F^2
-\alpha\eta\langle\nabla J(K^t),\overline S_t\rangle_F\\
&\le-\alpha\eta\beta_t\|\nabla J(K^t)\|_F^2
+\alpha\eta\|\nabla J(K^t)\|_F\,s_t,
\end{aligned}
\]
where the last step uses the Cauchy--Schwarz inequality and $\|\overline S_t\|_F\le s_t$.
For the quadratic term,
\[
\begin{aligned}
\frac L2\|K^{t+1}-K^t\|_F^2
&=\frac{L\alpha^2\eta^2}{2}
\|\beta_t\nabla J(K^t)+\overline S_t\|_F^2\\
&\le L\alpha^2\eta^2
\left(\beta_t^2\|\nabla J(K^t)\|_F^2
+\|\overline S_t\|_F^2\right)\\
&\le L\alpha^2\eta^2
\left(\beta_t^2\|\nabla J(K^t)\|_F^2+s_t^2\right).
\end{aligned}
\]
Thus, we have
\begin{align*}
J(K^{t+1})&\le J(K^t)
-\alpha\eta\beta_t\|\nabla J(K^t)\|_F^2
+\alpha\eta\|\nabla J(K^t)\|_F s_t+L\alpha^2\eta^2
\bigl(\beta_t^2\|\nabla J(K^t)\|_F^2+s_t^2\bigr)
\\& \le J(K^t)
-\alpha\eta\beta_t
\left(\frac34-\alpha x\beta_t\right)
\|\nabla J(K^t)\|_F^2+\alpha\eta\left(\frac1{\beta_t}+\alpha x\right)s_t^2,
\end{align*}
where the last inequality follows from Young's inequality,
$
\|\nabla J(K^t)\|_F s_t
\le\frac{\beta_t}{4}\|\nabla J(K^t)\|_F^2
+\frac{s_t^2}{\beta_t}.$

Since $
s_t\le\frac{L}{1-x}
\left(D_t+\eta\|\nabla J(K^t)\|_F\right),$
we have
\[
\begin{aligned}
s_t^2
&\le\frac{L^2}{(1-x)^2}
\left(D_t+\eta\|\nabla J(K^t)\|_F\right)^2\\
&\le\frac{2L^2}{(1-x)^2}
\left(D_t^2+\eta^2\|\nabla J(K^t)\|_F^2\right).
\end{aligned}
\]
Thus, for the third term,
\begin{align*}
\left(\frac1{\beta_t}+\alpha x\right)s_t^2
&\le
\frac{2(2+\alpha x)}{(1-x)^2}
L^2\left(D_t^2+\eta^2\|\nabla J(K^t)\|_F^2\right)
\\&\le 5L^2\left(D_t^2+\eta^2\|\nabla J(K^t)\|_F^2\right),
\end{align*}
where the second inequality follows from \(0\le x\le1/16\), \(\alpha x\le1/8\), and
\[
\frac{2(2+\alpha x)}{(1-x)^2}
\le
\frac{2(2+1/8)}{(1-1/16)^2}<5.
\]
For the coefficient of the second term,
\[
\beta_t\left(\frac34-\alpha x\beta_t\right)-5x^2
\ge\frac38-\frac{\alpha x}{4}-5x^2
\ge\frac{83}{256}>\frac3{10}.
\]
Consequently,
\[
J(K^{t+1})
\le J(K^t)
-\frac{3\alpha\eta}{10}\|\nabla J(K^t)\|_F^2
+5\alpha\eta L^2D_t^2.
\]

On the other hand,
from the previous bound on $D_{t+1}$, using $
(qa+b)^2\le qa^2+\frac{b^2}{1-q}$
with \(q=1-\kappa/2\in(0,1)\), we obtain
\[
D_{t+1}^2
\le
\left(1-\frac{\kappa}{2}\right)D_t^2
+\frac{25\alpha^2\eta^4L^2}{2\kappa}
\|\nabla J(K^t)\|_F^2.
\]
Then, we have
\begin{align*}
D_{t+1}^2-D_t^2
&\le
-\frac{\kappa}{2}D_t^2
+\frac{25\alpha^2\eta^4L^2}{2\kappa}
\|\nabla J(K^t)\|_F^2,\\
J(K^{t+1})-J(K^t)
&\le
-\frac{3\alpha\eta}{10}\|\nabla J(K^t)\|_F^2
+5\alpha\eta L^2D_t^2.
\end{align*}
Let $
c=\frac{20\alpha\eta L^2}{\kappa}$. Multiplying the first inequality by $c$ and adding the second,
we obtain
\begin{align*}
\mathcal V_{t+1}-\mathcal V_t
&\le
\left(
-\frac{3\alpha\eta}{10}
+c\frac{25\alpha^2\eta^4L^2}{2\kappa}
\right)\|\nabla J(K^t)\|_F^2+
\left(5\alpha\eta L^2-\frac{c\kappa}{2}\right)D_t^2.
\end{align*}
By the choice of $c$ and the definition $x=\eta L$,
\[
c\frac{25\alpha^2\eta^4L^2}{2\kappa}
=
\alpha\eta\frac{250\alpha^2x^4}{\kappa^2},
\qquad
5\alpha\eta L^2-\frac{c\kappa}{2}
=-5\alpha\eta L^2.
\]
Therefore,
\[
\mathcal V_{t+1}
\le
\mathcal V_t
-\alpha\eta
\left(\frac{3}{10}
-\frac{250\alpha^2x^4}{\kappa^2}\right)
\|\nabla J(K^t)\|_F^2
-5\alpha\eta L^2D_t^2.
\]

The stepsize conditions imply
$\alpha x/\kappa\le1/8$ and $x\le1/16$. Hence
 $\frac{250\alpha^2x^4}{\kappa^2}
=
250\left(\frac{\alpha x}{\kappa}\right)^2x^2
<
\frac1{20}.$
Since
$5\alpha\eta L^2=c\kappa/4$, it follows that
\[
\mathcal V_{t+1}
\le
\mathcal V_t
-\frac{\alpha\eta}{4}\|\nabla J(K^t)\|_F^2
-\frac{\kappa}{4}cD_t^2.
\]

Because $K^t\in\mathcal C_{\hat H}\subset\cC$, by Lemma~\ref{Hete_lem}, the gradient domination lemma gives 
\[
\mathcal V_{t+1}
\le
\left(1-\frac{\alpha\eta\mu}{2}\right)
\bigl(J(K^t)-J(K^\star)\bigr)
+
\left(1-\frac{\kappa}{4}\right)cD_t^2.
\]
Also, using $\mu\le L$ and $\alpha x/\kappa\le1/8$, $
\frac{\alpha\eta\mu}{2}
\le
\frac{\alpha\eta L}{2}
=
\frac{\alpha x}{2}
\le
\frac{\kappa}{4}.$
Thus, we get
\[
\mathcal V_{t+1}
\le
\left(1-\frac{\alpha\eta\mu}{2}\right)
\bigl(J(K^t)-J(K^\star)+cD_t^2\bigr)
=
\left(1-\frac{\alpha\eta\mu}{2}\right)\mathcal V_t.
\]

Finally, since the Lyapunov function is nonincreasing,
we obtain
\begin{align*}
J(K^{t+1})
&\le J(K^\star)+\mathcal V_{t+1}\\
&\le J(K^\star)+\mathcal V_0\\
&=
J(K_1)+\frac{20\alpha\eta^3L^2G_0^2}{\kappa}\\
&\le J(K_1)+\frac{1}{8}
<\hat{H}.
\end{align*}
Thus, we have
$K^{t+1}\in\mathcal C_{\hat{H}}$, which closes the induction.
\end{proof}

\subsection*{Generative AI Use}
The authors used AI tools to carry out the technical calculations while the majority of
underlying ideas and arguments were developed by the authors.  We have also used AI to assist with manuscript drafting and editing, and implementation of the numerical experiments. The authors reviewed and verified all AI-assisted content and take responsibility for the final content of the paper.

\end{document}